\documentclass[12pt]{amsart}

\usepackage[utf8]{inputenc}
\usepackage[T1]{fontenc}
\usepackage[all]{xy}
\usepackage[dvipsnames]{xcolor}
\usepackage{amsmath, amsfonts, amsthm, amssymb}
\usepackage[top=1in, bottom=1in, left=1in, right=1in]{geometry}
\usepackage[backref=page, colorlinks=true, allcolors=blue]{hyperref}
\usepackage[alphabetic,lite,backrefs]{amsrefs} 
\usepackage{tikz}
\usepackage{changepage}
\usepackage{mathrsfs}
\usepackage{tikz-cd}
\usepackage{bm} 
\usepackage{float}

\usepackage{appendix}
 
\usepackage{enumitem} 

\usepackage[colorinlistoftodos,prependcaption,textsize=scriptsize, obeyFinal]{todonotes}

\makeatletter
\providecommand\@dotsep{5}
\renewcommand{\listoftodos}[1][\@todonotes@todolistname]{%
  \@starttoc{tdo}{#1}}
\makeatother

\theoremstyle{plain}
	\newtheorem{theorem}{Theorem}[section]
	\newtheorem{lemma}[theorem]{Lemma}
    \newtheorem{corollary}[theorem]{Corollary}
    \newtheorem{proposition}[theorem]{Proposition}

\theoremstyle{definition}
    \newtheorem{defn}[theorem]{Definition}
    \newtheorem*{defn*}{Definition}
    \newtheorem{example}[theorem]{Example}
    \newtheorem*{example*}{Example}
    
\theoremstyle{remark}
	\newtheorem{remark}[theorem]{Remark}
	\newtheorem*{remark*}{Remark}

\usepackage{mathtools}

\DeclarePairedDelimiterX\Set[1]\{\}{#1}

\AtBeginEnvironment{example}{%
  \pushQED{\qed}%
}
\AtEndEnvironment{example}{\popQED\endexample}

\newcommand{\mc}[1]{\mathcal{#1}}
\renewcommand{\emptyset}{\varnothing}

 \newcommand{\longtwoheadrightarrow}{\relbar\joinrel\twoheadrightarrow}
\def\Z{{\mathbb{Z}}}
\def\R{{\mathbb{R}}}

\def\Q{{\mathbb{Q}}}

\def\kp{{\iota}}

\def\AT{\operatorname{A}_{\operatorname{T}}}
\DeclareMathOperator{\A}{A}

\newcommand{\PP}{\operatorname{PP}}
\DeclareMathOperator{\Pic}{Pic}
\DeclareMathOperator{\spn}{span}

\DeclareMathOperator{\coker}{coker}
\DeclareMathOperator{\rank}{rank}
\DeclareMathOperator{\reg}{reg}

\DeclareMathOperator{\Sym}{Sym}
\DeclareMathOperator{\Hom}{Hom}
\DeclareMathOperator{\Tor}{Tor}

\DeclareMathOperator{\MW}{MW}
\DeclareMathOperator{\cone}{cone}
\DeclareMathOperator{\codim}{codim}
\DeclareMathOperator{\im}{im}

\newcommand{\tensor} {\otimes}

\title{Homological Defects of the Forgetful Map in Toric Chow Cohomology}

\author{John Cobb}
\address{Department of Mathematics and Statistics, Auburn University, Auburn, AL}
\email{john.cobb@auburn.edu}
\urladdr{\href{https://johndcobb.github.io}{https://johndcobb.github.io}}

\author{Hal Schenck}
\address{Department of Mathematics and Statistics, Auburn University, Auburn, AL}
\email{hks0015@auburn.edu}
\urladdr{\href{https://webhome.auburn.edu/~hks0015/}{https://webhome.auburn.edu/~hks0015/}}

\begin{document}

\begin{abstract}
    Let $\Delta$ be a complete fan. Work of Payne identifies equivariant operational Chow cohomology of the associated toric variety $X_\Delta$ with the ring of integral piecewise polynomials on $\Delta$, and work of Fulton-Sturmfels identifies ordinary operational Chow cohomology with the ring of integral Minkowski weights. For nonsimplicial fans, the resulting forgetful map need not be an isomorphism. We introduce a graded defect module $\mathcal D_\Delta$ from the invariant-cycle relations in equivariant Chow homology which detects how far away the forgetful map is from being an isomorphism. A base-change exact sequence identifies the kernel and cokernel of the normalized forgetful map with $\Tor_2^S(\Z,\mc D_\Delta)$ and $\Tor_1^S(\Z,\mc D_\Delta)$, respectively. Over $\mathbb Q$, this relates surjectivity and injectivity in adjacent degrees, and shows that these are controlled by the regularity of $\mc D_\Delta$. In degree two, we show that the forgetful map is always injective after quotienting by the global linear splines. Our results yield explicit rank formulas extending the work of Katz-Payne; we demonstrate our results on complete toric threefolds.
\end{abstract}

\maketitle
\vspace{-0.25in} 

\section{Introduction}\label{sec: Introduction}
 \renewcommand*{\thetheorem}{\Alph{theorem}}
Any algebraic variety $X$ has operational Chow cohomology groups $\A^*(X) = \bigoplus_{k}\A^k(X)$ \cite{fulton1981categorical} and, when acted upon by a linear algebraic group $T$, equivariant Chow cohomology groups $\AT^*(X)$ \cite{EdidinGrahamEquivariant}. These cohomology groups have a natural graded ring structure and are related by a canonical forgetful map
\begin{equation*}
    \iota: \AT^*(X) \longrightarrow \A^*(X)
\end{equation*}
which forgets the $T$-equivariant structure. We consider the case in which $X=X_\Delta$ is a complete toric variety associated to a complete rational fan $\Delta$ in $N_\R = N\otimes_\Z \R$. Here, $N$ is a lattice of rank $d$, $M=\Hom(N,\Z)$ is the character lattice, and $S=\Sym_\Z(M)$ is graded by placing $M$ in degree one. 

The equivariant operational Chow ring of $X_\Delta$ is the ring $\PP^*(\Delta)$ of integral piecewise polynomial functions on $\Delta$, while its ordinary operational Chow ring is the ring $\MW^*(\Delta)$ of integral Minkowski weights \cites{PayneEquivariantChow2006, fulton1997intersection}. Global polynomials of positive degree vanish under $\kp$, so the map factors as 
\begin{equation*}
    \overline{\kp} : \PP^*(\Delta)/S_+\PP^*(\Delta) \longrightarrow \MW^*(\Delta).
\end{equation*}
If $\Delta$ is smooth, $\overline \kp$ is an isomorphism integrally; if $\Delta$ is simplicial, it is an isomorphism after tensoring with $\Q$ \cites{BrioneEquivarianttoSpline1997, katz2008piecewise}. Writing $\overline \kp^k$ for the degree-$k$ component, Katz--Payne show that $\overline \kp^1$ is always an isomorphism, recovering the fact that $\Pic(X_\Delta) \cong \A^1(X_\Delta)$. For nonsimplicial fans, however, neither injectivity nor surjectivity need hold. Katz--Payne exhibit complete projective toric threefolds for which $\overline \kp$ is not surjective in degree two and is not injective in degree three \cite{katz2008piecewise}*{Section 4}. In this paper, we show that these failures are not independent pathologies but manifestations of a single base-change obstruction, and we use this perspective to prove that $\overline{\kp}$ is injective in degree two for every complete fan.
\pagebreak

The equivariant and ordinary Chow homology groups of a toric variety have parallel presentations by invariant cycles and character-divisor relations. Dualizing these presentations produces a homogeneous map $\delta_\Delta$ between finite free $S$-modules. When its summands are ordered by cone codimension, $\delta_\Delta$ is block bidiagonal: its diagonal blocks record multiplication by characters, while its adjacent constant blocks record the character-divisor relations and specialize to the usual Minkowski balancing matrices. Its kernel is $\AT^*(X_\Delta)$, while the kernel after the specialization $S\to\Z=S/S_+$ is $\A^*(X_\Delta)$. 
We define the \emph{defect module} to be
\[
    \mc D_\Delta=\coker(\delta_\Delta).
\]
The first result identifies the kernel and cokernel defects of $\overline \kp$ with the first two Koszul homology modules of $\mc D_\Delta$.

\begin{theorem}\label{thm: intro-defect sequence}
    For every complete fan $\Delta$, there is an exact sequence 
    \begin{equation*}
        0\longrightarrow\Tor_2^S(\Z,\mc D_\Delta)
        \longrightarrow \PP^*(\Delta)/S_+\PP^*(\Delta)
        \stackrel{\overline \kp}{\longrightarrow}
        \MW^*(\Delta)
        \longrightarrow\Tor_1^S(\Z,\mc D_\Delta)
        \longrightarrow0.
    \end{equation*}
    In particular, in every degree $k$, 
    \begin{equation*}
        \frac{\ker(\kp^k)}{M\AT^{k-1}(X_\Delta)} \cong \Tor_2^S(\Z,\mc D_\Delta)_k, \qquad 
        \coker(\kp^k) \cong \Tor_1^S(\Z,\mc D_\Delta)_k.
    \end{equation*}
\end{theorem}

Given that 
\begin{equation*}
    \frac{\PP^*(\Delta)}{S_+\PP^*(\Delta)} \cong \ker(\delta_\Delta) \otimes_S \Z,
\end{equation*}
the forgetful map $\overline{\kp}^*$ is exactly a map
\begin{equation*}
    \ker(\delta_\Delta) \otimes_S \Z \longrightarrow \ker(\delta_\Delta \otimes \Z)
\end{equation*}
and therefore measures the failure of taking kernels to commute with base change. By Theorem \ref{thm: intro-defect sequence}, this failure is determined by the syzygies of $\mc D_\Delta$. Aside from making these defects easily computable, the theorem yields several consequences that link defects in different degrees.

\begin{corollary}\label{cor: intro-regularity}
Let $k\geq 0$. If $\overline{\kp}_{\Q}^j$ is surjective for every $0\leq j\leq k$, then $\overline{\kp}_{\Q}^j$ is injective for every $0\leq j\leq k+1$. Furthermore, if $r=\reg\bigl((\mc D_\Delta)_{\Q}\bigr)$, then $\overline{\kp}_{\Q}^j$ is surjective for $j>r+1$ and injective for $j>r+2$. Equivalently,
\[
\coker(\kp_{\Q}^j)=0 \quad\text{for }j>r+1,
\qquad
\ker(\kp_{\Q}^j)=M_{\Q}\PP^{j-1}(\Delta)_{\Q}
\quad\text{for }j>r+2.
\]
\end{corollary}

The same presentation also recovers the lower bound
$\sum_{j=0}^d\dim_\Q\A^j(X_\Delta)_\Q\geq |\Delta_d|$ and identifies the case where equality holds with freeness of $(\mc D_\Delta)_\Q$ (see \ref{cor: inequality characterization}).

Using the fact that $\overline{\kp}^1$ is always an isomorphism and the identification with the Koszul homology of $\mc D_\Delta$, we analyze the lowest-degree strands of the Koszul complex to show that no excess kernel occurs in degree two. 
Determining the universal relations among products of global linear forms and linear splines then upgrades this injectivity statement to the following exact sequence.

\begin{theorem}\label{thm: intro-deg2sequence}
    Let $\Delta$ be a complete fan of dimension $d$. The map 
    \begin{equation*}
        \overline \kp^2 : \PP^2(\Delta)/M\PP^1(\Delta) \longrightarrow \MW^2(\Delta)
    \end{equation*}
    is injective, or equivalently $\ker(\kp^2) = M\PP^1(\Delta)$ for the original map $\kp^2:\PP^2(\Delta)\to\MW^2(\Delta)$. More precisely, there is a natural exact sequence
    \[
    0\longrightarrow\wedge^2M \longrightarrow M\otimes_\Z\PP^1(\Delta) \longrightarrow
    \PP^2(\Delta) \longrightarrow \A^2(X_\Delta) \longrightarrow \Tor_1^S(\Z,\mc D_\Delta)_2
    \longrightarrow 0.
    \]
    Consequently, we can compute directly that 
    \begin{align*}
        \dim_\Q\ker(\kp^2_\Q)&=d\dim_\Q \Pic(X_\Delta)_\Q +\binom{d+1}{2}\\
    \dim_\Q\im(\kp^2_\Q)&=\dim_\Q\PP^2(\Delta)_\Q- d\dim_\Q \Pic(X_\Delta)_\Q-\binom{d+1}{2}.
    \end{align*}
\end{theorem}

The image of $\kp^2$ is therefore the group of genuinely new quadratic generators of the spline module. For complete toric threefolds, the target has rank $|\Delta_1|-3$, so Theorem \ref{thm: intro-deg2sequence} gives explicit formulas for the kernel, image, and cokernel in terms of $\dim_\Q \Pic(X_\Delta)_\Q$ and $\dim_\Q \PP^2(\Delta)_\Q$. In Section \ref{sec: threefolds}, we apply these formulas to several threefold examples, including the examples of Katz--Payne.

The defect module gives a practical way to test whether the normalized rational forgetful map is an isomorphism: Corollary~\ref{cor: inequality characterization} reduces this to a rank comparison for $\delta_\Delta$, while Corollary~\ref{cor: intro-regularity} bounds the degrees in which defects can occur. It remains to find geometric or combinatorial conditions on the fan that ensure freeness of $(\mc D_\Delta)_\Q$ or bound its regularity, and to understand how these invariants change under subdivision. The examples below illustrate these questions but do not provide such general criteria.

\subsection*{Data Availability}
Macaulay2 code and instructions for verifying the rational computations in all examples of this paper are available in the public GitHub repository \emph{NonsimplicialSplines} at \url{https://github.com/johndcobb/NonsimplicialSplines}.

\subsection*{Acknowledgements} 
Cobb was supported by National Science Foundation Grant DMS-2402199. Schenck was supported by Simons Grant CSM26-0382, the Knut and Alice Wallenberg Foundation, and the R.K. Brown endowment. Computations in Macaulay2 \cite{M2} were helpful in the development of this paper; no AI was used at any point in this work.

\renewcommand*{\thetheorem}{\thesection.\arabic{theorem}}
\section{The defect module}\label{sec: defect module}

For a cone $\tau\in \Delta$, let $N_\tau = N \cap \spn_\R(\tau)$ and $M(\tau) = M\cap \tau^\perp$. We will write $\Delta_k$ for the set of $k$-dimensional cones of $\Delta$. If $\tau \prec \sigma$, and $\dim\sigma=\dim\tau+1$, let $n_{\sigma/\tau}$ be the primitive generator of the rank-one lattice $N_\sigma/N_\tau$ lying in the image of $\sigma$. For $m\in M(\tau)$, the character $\chi^m$ is a rational function on
the orbit closure $V(\tau)$, with principal divisor
\begin{equation*}\label{eq:principal-divisor}
    \operatorname{div}_{V(\tau)}(\chi^m)
    = \sum_{\substack{\sigma\supset\tau\\
                    \dim\sigma=\dim\tau+1}}
    \langle m,n_{\sigma/\tau}\rangle[V(\sigma)].
\end{equation*}
In equivariant Chow homology the corresponding relation is
\begin{equation}\label{eq:equivariant-cycle-relation}
    m[V(\tau)]
    -
    \sum_{\substack{\sigma\supset\tau\\
                    \dim\sigma=\dim\tau+1}}
    \langle m,n_{\sigma/\tau}\rangle[V(\sigma)]
    =0.
\end{equation}
The invariant cycles \eqref{eq:equivariant-cycle-relation} generate equivariant Chow homology $\operatorname{A}^{\operatorname{T}}_*(X_\Delta)$ with precisely these relations, and specializing along $S\to S/S_+ = \Z$ recovers a presentation of ordinary Chow homology $\A_*(X_\Delta)$ \cite{BrioneEquivarianttoSpline1997}*{Theorem~2.1}.

We package the relations \eqref{eq:equivariant-cycle-relation} into two graded finite free $S$-modules. Set
\begin{equation*}
    P_0(\Delta) = \bigoplus_{\tau \in \Delta} S(-\codim \tau) e_\tau, \qquad 
    P_1(\Delta) = \bigoplus_{\tau \in \Delta} S(1-\codim \tau) \otimes_\Z M(\tau)^\vee.
\end{equation*}
All generators of $P_0(\Delta)$ and $P_1(\Delta)$ have nonnegative degree. The graded $S$-dual of the relation map in \eqref{eq:equivariant-cycle-relation} is the homogeneous $S$-linear map
\begin{equation*}
    \delta_\Delta : P_0(\Delta) \longrightarrow P_1(\Delta), \qquad (\delta_\Delta f)_\tau(m) = mf_\tau - \sum_{\substack{\sigma\supset\tau\\
                    \dim\sigma=\dim\tau+1}} \langle m , n_{\sigma/\tau} \rangle f_\sigma,
\end{equation*}
where $m\in M(\tau)$. Dualizing the equivariant and ordinary invariant-cycle presentations gives
\begin{equation*}
    \ker(\delta_\Delta) = \AT^*(X_\Delta) \cong \PP^*(\Delta),\qquad \ker(\delta_\Delta \otimes_S \Z) \cong \A^*(X_\Delta) \cong \MW^*(\Delta).
\end{equation*}
After specializing the kernel, the component indexed by $\tau$ is exactly the Minkowski balancing equation at $\tau$. Under these identifications, the comparison of the two kernels is the Katz-Payne forgetful map, as the following remark makes explicit. 
Since $\ker(\delta_\Delta) \otimes_S \Z \cong \AT^*(X_\Delta)/S_+\AT^*(X_\Delta)$, the map $\overline \kp$ can be written as 
\begin{equation*}
    \overline \kp : \ker(\delta_\Delta) \otimes_S \Z \longrightarrow \ker(\delta_\Delta \otimes_S \Z).
\end{equation*}
Thus the kernel and cokernel of the normalized forgetful map $\overline\kp$ arise exactly from the failure of commutativity of taking kernels with base change.

\begin{remark}
    Katz--Payne gave formulas for the forgetful map $\kp$ in terms of equivariant multiplicities \cite{katz2008piecewise} which can be connected to the description above as follows. Let $f\in\PP^k(\Delta)$, and write $f_\sigma\in S_k$ for its polynomial piece on a maximal cone $\sigma$.  If $\tau\preceq\sigma$, let $e_{\sigma,\tau}$ denote the equivariant multiplicity of the image of $\sigma$ in the quotient fan transverse to $\tau$.  It is a homogeneous rational function in $\operatorname{Frac}\Sym(M(\tau))$ of degree $(-\codim(\tau))$, characterized by additivity under subdivision; for a singular cone it may be computed by summing the contributions from a unimodular subdivision.

Under the isomorphism $\PP^*(\Delta)\cong\ker(\delta_\Delta)$, the spline $f$ corresponds to the tuple $\Phi(f)=(\Phi(f)_\tau)_{\tau\in\Delta}$ with
\begin{equation}\label{eq:katz-payne-kernel-coordinates}
    \Phi(f)_\tau =
    \sum_{\substack{\sigma\in\Delta_d\\ \sigma\supseteq\tau}}
    e_{\sigma,\tau}f_\sigma
    \in S_{k-\codim(\tau)}.
\end{equation}
In particular, after tensoring with $\Q$, the graded matrix $\delta_\Delta$ computes every spline dimension: $\dim_\Q\PP^k(\Delta)_\Q$ is the nullity of its degree-$k$ component.
Katz--Payne prove that the rational expression in \eqref{eq:katz-payne-kernel-coordinates} is a polynomial. When $\codim \tau = k$, these constants form the codimension-$k$ Minkowski weight $\kp^k(f)$ \cite{katz2008piecewise}*{Proposition~1.2 and Theorem~1.4}. After base change $S\to\Z$, a component with $\codim \tau<k$ has positive polynomial degree and is killed, while a component with $\codim \tau>k$ is already zero. Thus exactly the components with $\codim \tau=k$ survive, and the comparison between the two kernels is the Katz--Payne map in these coordinates; for an illustration of this, see Example \ref{ex: defect-free}. The presentation $\delta_\Delta$ above packages that formula so that the failure of kernels to commute with base change can be studied by homological methods.
\end{remark}

\begin{defn}\label{def: defect-module}
    The \emph{defect module} of $\Delta$ is the finitely generated graded
$S$-module
\[
    \mc D_\Delta=\coker(\delta_\Delta).
\]
\end{defn}

Theorem \ref{thm: intro-defect sequence}, to be proved after a brief homological lemma, records the obstructions for $\overline \kp$ to be an isomorphism in terms of the syzygies of the defect module $\mc D_\Delta$.

\begin{lemma}\label{lem:kernel-base-change}
Let $\delta:P_0\to P_1$ be a homomorphism of finite free $S$-modules, put $K=\ker\delta$, and put $D=\coker\delta$.  There is a natural exact sequence
\[
0\longrightarrow\Tor_2^S(\Z,D)
\longrightarrow K\tensor_S\Z
\longrightarrow\ker(\delta\tensor_S\Z)
\longrightarrow\Tor_1^S(\Z,D)
\longrightarrow0.
\]
\end{lemma}
\begin{proof}
Put $I=\im\delta$ and tensor the two exact sequences
\[
0\longrightarrow K\longrightarrow P_0\longrightarrow I\longrightarrow0,
\qquad
0\longrightarrow I\longrightarrow P_1\longrightarrow D\longrightarrow0
\]
with $\Z$ over $S$.  Since $P_0$ and $P_1$ are free, the first sequence identifies the kernel of $K\tensor_S\Z\to P_0\tensor_S\Z$ with $\Tor_1^S(\Z,I)$, and the second identifies
\[
\Tor_1^S(\Z,I)\cong\Tor_2^S(\Z,D) \quad \text{and} \quad \ker(I\tensor_S\Z\to P_1\tensor_S\Z) \cong \Tor_1^S(\Z,D).
\]
The map $\delta \otimes_S \Z$ factors as 
\begin{equation*}
    P_0\tensor_S\Z\stackrel{f}{\longtwoheadrightarrow} I\tensor_S\Z \stackrel{g}{\longrightarrow} P_1\tensor_S\Z,
\end{equation*}
and the first arrow is surjective. Applying the snake lemma to the commutative diagram
\begin{center}
    \begin{tikzcd}
        0 \ar[r] & \ker(f) \ar[d] \ar[r] & P_0 \otimes_S \Z \ar[d, "\delta \otimes_S \Z"] \ar[r] & I\otimes_S \Z  \ar[r] \ar[d, "g"] & 0\\
         & 0 \ar[r] &  P_1 \otimes_S \Z \ar[r] &  P_1 \otimes_S \Z \ar[r] & 0 
    \end{tikzcd}
\end{center}
gives the exact sequence
\begin{equation*}
    0 \longrightarrow \ker(f) \longrightarrow \ker(\delta\otimes_S \Z) \longrightarrow \Tor_1^S(\Z,D) \to  0.
\end{equation*}
Splicing this together with the sequence 
\begin{equation*}
    0 \longrightarrow \Tor_2^S(\Z,D) \longrightarrow
    K \otimes \Z \longrightarrow
    \ker(f) \longrightarrow 0
\end{equation*}
coming from the exact sequence at the beginning of the proof gives the result.
\end{proof}

With this set up, the proof of Theorem \ref{thm: intro-defect sequence} and Corollary \ref{cor: intro-regularity} is simple.

\begin{proof}[Proof of Theorem \ref{thm: intro-defect sequence}]
    Apply Lemma \ref{lem:kernel-base-change} to $\delta_\Delta$ and use the fact that 
    \begin{equation*}
    \ker(\delta_\Delta) = \AT^*(X_\Delta) \qquad  \ker(\delta_\Delta \otimes_S \Z) \cong \A^*(X_\Delta).
\end{equation*}
    Since $\ker(\delta_\Delta)\otimes_S \Z \cong \AT^*(X_\Delta)/S_+\AT^*(X_\Delta)$, the middle map is $\overline{\kp}$.
\end{proof}

\begin{proof}[Proof of Corollary \ref{cor: intro-regularity}]
    First, we prove that if $\overline{\kp}_{\Q}^j$ is surjective for every $0\leq j\leq k$, then $\overline{\kp}_{\Q}^j$ is injective for every $0\leq j\leq k+1$.  Put $S_\Q = \Sym_\Q(M_\Q)$ and $D = (\mc D_\Delta)_\Q$, and let $F_\bullet$ be a minimal graded free resolution of $D$. Flat base change from $\Z$ to $\Q$ identifies the rationalization of the Tor modules in Theorem \ref{thm: intro-defect sequence} with $\Tor_i^{S_\Q}(\Q,D)$. Write $\beta_{i,j}^{S_\Q}(D)=\dim_\Q\Tor_i^{S_\Q}(\Q,D)_j$. The hypothesis therefore says that
    \begin{equation*}
        \beta_{1,j}^{S_\Q}(D) = 0\qquad \text{for every } j\leq k.
    \end{equation*}
    Suppose that $\beta_{2,q}^{S_\Q}(D)\neq 0$ for some $q\leq k+1$. A corresponding summand $S(-q)$ of $F_2$ has a nonzero component under the differential $F_2 \to F_1$: otherwise its basis element would not lie in the image of $F_3$, which is contained in the homogeneous maximal ideal times $F_2$, contradicting exactness. 
    Since the resolution is minimal, this component lands in a summand $S_\Q(-p)$ of $F_1$ with $p<q\leq k+1$. Thus $\beta_{1,p}^{S_\Q}(D) \neq 0$ for some $p\leq k$, a contradiction.

    For the regularity statement, note that by definition, we have
    \begin{equation*}
        \beta_{1,j}^{S_{\Q}}\bigl((\mc D_\Delta)_{\Q}\bigr)=0
        \quad\text{for }j>r+1,\qquad
        \beta_{2,j}^{S_{\Q}}\bigl((\mc D_\Delta)_{\Q}\bigr)=0
        \quad\text{for }j>r+2.
    \end{equation*}
    The result follows from Theorem \ref{thm: intro-defect sequence}.
\end{proof}

For completeness, the same presentation recovers the following numerical bound and gives a characterization of equality.

\begin{corollary}\label{cor: inequality characterization}
    Let $\Delta$ be a complete $d$-dimensional fan. Then
    \begin{equation*}
        \sum_{k=0}^d \dim_\Q \A^k(X_\Delta)_\Q \geq |\Delta_d|.
    \end{equation*}
    Equality holds if and only if the map $\overline \kp_\Q$ is an isomorphism, or equivalently if and only if $(\mc D_\Delta)_\Q$ is a free $S_\Q$-module.
\end{corollary}
\begin{proof}
    Let $K$ be the fraction field of $S_\Q$. Set $a=\rank_{S_\Q} P_0(\Delta)_\Q$ and we'll write $\delta_\Delta$ for the presentation map after extending scalars to $\Q$. Over $K$, all nonzero linear forms are units, so the compatibility conditions between polynomial pieces disappear and  $\ker(\delta_\Delta \otimes_{S_\Q} K) \cong K^{|\Delta_d|}$. Thus, if $t$ denotes the generic rank of $\delta_\Delta$, then $t=a-|\Delta_d|$. Since $\ker(\delta_\Delta \otimes_{S_\Q} \Q) \cong \A^*(X_\Delta)_\Q$, and matrix rank cannot increase under specialization,
    \begin{equation*}
        \sum_{k=0}^d \dim_\Q \A^k(X_\Delta)_\Q = a - \rank_\Q(\delta_\Delta \otimes_{S_\Q} \Q) \geq |\Delta_d|.
    \end{equation*}
    If $t=0$, then $\delta_\Delta =0$ and $(\mc D_\Delta)_\Q$ is free. Suppose $t>0$. Equality means that the specialization of $\delta_\Delta$ has its generic rank $t$, so some $t\times t$ minor is nonzero at the origin. This minor is homogeneous, hence it is a unit. Since every $(t+1)\times (t+1)$ minor vanishes, row and column reduction put $\delta_\Delta$ in block form $\operatorname{diag}(I_t,0)$; thus $(\mc D_\Delta)_\Q$ is free. Conversely, if $(\mc D_\Delta)_\Q$ is free, the presentation splits through $\im(\delta_\Delta)$, so specialization preserves rank $t$. Finally, Theorem \ref{thm: intro-defect sequence} shows that freeness implies that $\overline \kp_\Q$ is an isomorphism. Conversely, an isomorphism forces $\Tor_1^{S_\Q}(\Q,(\mc D_\Delta)_\Q) = 0$, which implies freeness by a minimal graded free resolution.
\end{proof}

\begin{remark*}[Toric variety bundles]
The defect-module construction developed here can be adapted to toric variety bundles using the Chow-theoretic presentations of Carocci--Monin--Nabijou \cite{carocci2026chow}. For a smooth base $B$ and complete fibre fan $\Delta$ in their setting, one can apply the argument of Lemma~\ref{lem:kernel-base-change} with the specialization $S\to\A^*(B)$, $m\mapsto c_1(L(m))$, where $L(m)$ are the line bundles defining the bundle. This suggests studying the groups $\Tor_i^S(\A^*(B),\mc D_\Delta)$, $i=1,2$, to understand which Chow classes lift equivariantly and how the obstructions depend on the bundle's twisting data. 
\end{remark*}

\section{The forgetful map in degree two}\label{sec: degree two}
We now use the lowest-degree strands of the Koszul complex of $\mc D_\Delta$ to prove that $\overline \kp$ is always injective in degree two, even over $\Z$. Note that the statement follows over $\Q$ from Corollary \ref{cor: intro-regularity} and the fact that $\kp^1$ is surjective.

\begin{proposition}\label{prop: injective in deg 2}
    Let $\Delta$ be a complete fan. Then 
    \[
    \overline{\kp}^2:
    \PP^2(\Delta)/M\PP^1(\Delta)
    \longrightarrow \MW^2(\Delta)
\]
is injective. Equivalently, $\ker(\kp^2) = M\PP^1(\Delta)$ for the original map $\kp^2:\PP^2(\Delta)\to\MW^2(\Delta)$.
\end{proposition}
\begin{proof}
    Put $\mc D = \mc D_\Delta$. Since the generators of $P_0(\Delta)$ and $P_1(\Delta)$ have nonnegative degree, $\mc D_j=0$ for $j<0$. The Koszul complex on $M$ is a free $S$-resolution of $\Z = S/S_+$. After tensoring with $\mc D$, its degree-one strand contains
    \begin{equation*}
        0 \longrightarrow M\otimes_\Z \mc D_0 \stackrel{\mu_0}{\longrightarrow} \mc D_1,
    \end{equation*}
    where $\mu_0(m \otimes u) = mu$. Therefore $\Tor_1^S(\Z,\mc D)_1 = \ker(\mu_0)$. Katz--Payne show that $\overline \kp^1$ is surjective \cite[Theorem 4.5]{katz2008piecewise}; Theorem \ref{thm: intro-defect sequence} therefore gives $\Tor_1^S(\Z,\mc D)_1=0$, so $\mu_0$ is injective.

    The relevant part of the degree-two strand of the Koszul complex is
    \begin{equation*}
        0 \longrightarrow \wedge^2 M \otimes_\Z \mc D_0 \stackrel{d_2}{\longrightarrow} M \otimes_\Z \mc D_1;
    \end{equation*}
    we wish to show that $d_2$ is injective so that $\Tor_2^S(\Z,\mc D)_2 = 0$.
    We can factor $d_2$ as the composition
    \begin{equation*}
        \wedge^2 M \otimes_\Z \mc D_0 \stackrel{a\otimes 1}{\longrightarrow}
        M \otimes_\Z M \otimes_\Z \mc D_0 \stackrel{1 \otimes \mu_0}{\longrightarrow}
        M \otimes_\Z \mc D_1,
    \end{equation*}
    where $a(m\wedge n) = m\otimes n - n\otimes m$. The map $1\otimes \mu_0$ is injective because $M$ is free and $\mu_0$ is injective. The map $a \otimes 1$ is injective since $a$ sits in the split exact sequence 
    \begin{equation*}
        0 \longrightarrow \wedge^2 M \stackrel{a}{\longrightarrow} M\otimes_\Z M \longrightarrow \Sym^2(M) \longrightarrow 0.
    \end{equation*}
    Thus $d_2$ is injective.
\end{proof}

Proposition \ref{prop: injective in deg 2} identifies $\ker(\kp^2)$ as the image of the multiplication map 
\begin{equation*}
    \mu: M\otimes_\Z \PP^1(\Delta) \longrightarrow \PP^2(\Delta).
\end{equation*}
It remains to determine the relations among these products and to identify the cokernel. 
Define 
\begin{equation*}
    a : \wedge^2 M \longrightarrow M\otimes_\Z \PP^1(\Delta), \qquad a(m\wedge n) = m\otimes n - n\otimes m.
\end{equation*}
The following Lemma extracts the hard part of the proof of Theorem \ref{thm: intro-deg2sequence}.

\begin{lemma}\label{lem: first part of sequence}
    Let $\Delta$ be a complete fan. The sequence 
    \begin{equation*}
        0 \longrightarrow \wedge^2 M \stackrel{a}{\longrightarrow} M\otimes_\Z \PP^1(\Delta) \stackrel{\mu}{\longrightarrow} \PP^2(\Delta)
    \end{equation*}
    is exact.
\end{lemma}
\begin{proof}
    The inclusion of global linear forms $M\longrightarrow\PP^1(\Delta)$ is injective because the support of a complete fan spans $N_\R$. Since $M$ is free, the resulting map $M\otimes_\Z M\longrightarrow M\otimes_\Z\PP^1(\Delta)$ is injective. The split injection $\wedge^2M\longrightarrow M\otimes_\Z M$ used in Proposition \ref{prop: injective in deg 2} therefore shows that $a$ is injective. It is clear that $\im(a) \subseteq \ker(\mu)$. For the reverse inclusion, let 
    \begin{equation*}
        T = \sum_b m_b \otimes f_b \in \ker(\mu).
    \end{equation*}
    For a maximal cone $\sigma$ in $\Delta$, set
    \begin{equation*}
        T_\sigma = \sum_b m_b \otimes f_{b}|_\sigma \in M\otimes_\Z M.
    \end{equation*}
    Since $\mu(T) = 0$, we have $T_\sigma \in \im(\wedge^2 M \to M\otimes M)$. Suppose that two maximal cones $\sigma$ and $\sigma'$ meet along a codimension-one cone $\tau$, and choose a primitive generator $\ell_\tau$ of $M(\tau)$. Each $f_b$ is piecewise linear, hence there is an integer $\lambda_b$ such that $f_b|_\sigma - f_b|_{\sigma'} = \lambda_b \ell_\tau$. It follows that
    \begin{equation*}
        T_\sigma - T_{\sigma'} = \left( \sum_b \lambda_b m_b\right) \otimes \ell_\tau.
    \end{equation*}
    Since $T_\sigma$ and $T_{\sigma'}$ both map to zero under $\mu$, we have $\left( \sum_b \lambda_b m_b\right) \ell_\tau = 0$ in $\Sym(M)$. 
    Using $\ell_\tau \neq 0$, we have $\sum_b \lambda_b m_b = 0$ and therefore $T_\sigma = T_{\sigma'}$. 

    The adjacency graph of the maximal cones of a complete fan is connected. Thus all $T_\sigma$ equal the image of one element $r \in \wedge^2 M$. The element $T-a(r)$ restricts to zero on every maximal cone, thus $T=a(r)$ and $\ker(\mu) = \im(a)$.
\end{proof}

\begin{proof}[Proof of Theorem \ref{thm: intro-deg2sequence}]
    Injectivity of $\overline \kp^2$ is Proposition \ref{prop: injective in deg 2}, and exactness at the first three terms of the sequence follows from Lemma \ref{lem: first part of sequence}. Exactness at $A^2(X_\Delta)$ and the final term follows from Theorem \ref{thm: intro-defect sequence}. Tensoring the left part of the sequence with $\Q$ gives
    \begin{equation*}
        \dim_\Q M_\Q \PP^1(\Delta)_\Q = d\dim_\Q \PP^1(\Delta)_\Q - \binom{d}{2}.
    \end{equation*}
    Since $\overline\kp^1$ is an isomorphism and $\A^1(X_\Delta) \cong \Pic(X_\Delta)$, we obtain the dimension formula $\dim_\Q \PP^1(\Delta)_\Q = d + \dim_\Q \Pic(X_\Delta)_\Q$.
    The two dimension formulas follow.
\end{proof}

Theorem \ref{thm: intro-deg2sequence} also identifies 
\begin{equation*}
    \PP^2(\Delta)/M\PP^1(\Delta)\cong\im(\kp^2)
\end{equation*}
The image is a subgroup of the free abelian group $\MW^2(\Delta)$, so this quotient is torsion-free; after tensoring with $\Q$, it is the degree-two space of minimal homogeneous $S_\Q$-module generators of $\PP^*(\Delta)_\Q$. 

\begin{corollary}
    Suppose that the product map 
    \begin{equation*}
        \Sym^2\A^1(X_\Delta) \longrightarrow \A^2(X_\Delta)
    \end{equation*}
    is surjective. Then $\kp^2$ is surjective and there is an exact sequence
    \begin{equation*}
        0\longrightarrow\wedge^2M\longrightarrow M\otimes_\Z\PP^1(\Delta)\longrightarrow\PP^2(\Delta)\longrightarrow\A^2(X_\Delta)\longrightarrow0.
    \end{equation*}
    In particular, $\A^2(X_\Delta)\cong\PP^2(\Delta)/M\PP^1(\Delta)$. 
\end{corollary}
\begin{proof}
Every class in $\A^1(X_\Delta)$ lifts through $\kp^1$. By multiplicativity, the product of two such classes lifts through $\kp^2$, so the hypothesis makes $\kp^2$ surjective. The result now follows from Theorem \ref{thm: intro-deg2sequence}.
\end{proof}

\section{Complete toric threefolds}\label{sec: threefolds}
Let $\Delta$ be a complete three-dimensional fan. For each ray $\rho \in \Delta_1$ let $v_\rho$ be its primitive generator. Codimension-two Minkowski weights are integer weights on the rays satisfying
$\sum_\rho c_\rho v_\rho=0$. Since the ray generators span $N_\Q$, tensoring this balancing map with $\Q$ gives
\begin{equation*}\label{CLXeqn}
    \dim_\Q \A^2(X_\Delta)_\Q = |\Delta_1| - 3.
\end{equation*}

Using the isomorphism $\overline\kp^1$ and the fact $\A^1(X_\Delta) \cong \Pic(X_\Delta)$, we know that
\[\dim_\Q \PP^1(\Delta)_\Q = 3 + \dim_\Q \Pic(X_\Delta)_\Q.\] 
Therefore
\begin{align*}
    \dim_\Q \ker(\kp^2_\Q) &= 3\dim_\Q \Pic(X_\Delta)_\Q+6,\\
    \dim_\Q \im(\kp^2_\Q) &= \dim_\Q \PP^2(\Delta)_\Q - 3\dim_\Q \Pic(X_\Delta)_\Q -6,\\
    \dim_\Q \coker(\kp^2_\Q) &= |\Delta_1|+3\dim_\Q \Pic(X_\Delta)_\Q-\dim_\Q \PP^2(\Delta)_\Q+3
\end{align*}
In particular, 
\begin{equation*}
    \kp^2_\Q \text{ is surjective } \iff \dim_\Q \PP^2(\Delta)_\Q=3\dim_\Q \Pic(X_\Delta)_\Q+|\Delta_1|+3,
\end{equation*}
and nonnegativity of the image and cokernel gives 
\begin{equation*}
    3\dim_\Q \Pic(X_\Delta)_\Q+6 \leq \dim_\Q \PP^2(\Delta)_\Q \leq 3\dim_\Q \Pic(X_\Delta)_\Q+|\Delta_1|+3.
\end{equation*}

For a projective toric threefold, these formulas determine the rational rank of the forgetful map in every degree. Indeed, if $H$ is an ample Cartier divisor, then $H$ lifts through $\kp^1$ and $H^3\neq0$ spans $\A^3(X_\Delta)_\Q$, so $\kp^3_\Q$ is surjective.

\subsection{Examples}
The file \texttt{verify-examples.m2} in the repository linked in the Data Availability statement contains the rational presentation matrices for Examples~\ref{ex: defect-free} and~\ref{TriPrism}, with their grading shifts, checks their defect-module decompositions and Hilbert series, and reproduces the three tables below. The accompanying instructions explain how to run the computations.
We first compute two defect modules directly and then revisit the examples of Katz--Payne \cite{katz2008piecewise}*{Section~4}. Example~\ref{ex: defect-free} shows that nonsimpliciality alone need not produce a rational defect, while the triangular prism of Example~\ref{TriPrism} has defects in degrees two and three.

\begin{example}[A defect-free nonsimplicial fan]\label{ex: defect-free}
    Let $\Delta$ have rays generated by 
    \begin{equation*}
        (\pm 1, \pm1, 1) \quad \text{and} \quad (0,0,-1).
    \end{equation*}
    There is one nonsimplicial maximal cone generated by the first four rays and four simplicial maximal cones obtained by joining $(0,0,-1)$ to the four two-dimensional faces of the non-simplicial cone. The fan has one zero cone, five rays, eight two-dimensional cones and five maximal cones, so
    \begin{align*}
        P_0(\Delta)_\Q &= S_\Q(-3) \oplus S_\Q(-2)^5 \oplus S_\Q(-1)^8 \oplus S_\Q^5,\\
        P_1(\Delta)_\Q &= S_\Q(-2)^3 \oplus S_\Q(-1)^{10} \oplus S_\Q^8.
    \end{align*}
    To display the presentation matrix $\delta_\Delta$ explicitly, write $\rho_i=\cone(v_i)$ and order the ray generators as follows:
    \begin{equation*}
        v_0=(0,0,-1), \quad v_1=(-1,-1,1),\quad v_2=(1,-1,1), \quad v_3=(1,1,1), \quad v_4=(-1,1,1).
    \end{equation*}
    The four two-dimensional cones containing the lower ray are
    \begin{equation*}
        a_1=\operatorname{cone}(v_0,v_1), \quad a_2=\operatorname{cone}(v_0,v_2), \quad a_3=\operatorname{cone}(v_0,v_3), \quad a_4=\operatorname{cone}(v_0,v_4).
    \end{equation*}
    The four two-dimensional cones forming the boundary of the upper square are
    \begin{equation*}
        b_1=\operatorname{cone}(v_1,v_2),\quad b_2=\operatorname{cone}(v_2,v_3), \quad
    b_3=\operatorname{cone}(v_3,v_4), \quad  b_4=\operatorname{cone}(v_4,v_1).
    \end{equation*}
    The nonsimplicial maximal cone is $\kappa_5 = \operatorname{cone}(v_1,v_2,v_3,v_4)$ and the four simplicial maximal cones are
    \begin{equation*}
        \kappa_1=\operatorname{cone}(v_0,v_1,v_2),\quad
    \kappa_2=\operatorname{cone}(v_0,v_2,v_3),\quad
    \kappa_3=\operatorname{cone}(v_0,v_3,v_4),\quad
    \kappa_4=\operatorname{cone}(v_0,v_4,v_1).
    \end{equation*}
    The presentation matrix $\delta_\Delta$ is:

    \begin{center}
\begingroup
\tiny
\setlength{\arraycolsep}{1.5pt}
\renewcommand{\arraystretch}{1.08}
\resizebox{\textwidth}{!}{%
$\displaystyle
\bordermatrix{
& \emptyset
& \rho_0
& \rho_1
& \rho_2
& \rho_3
& \rho_4
& a_1
& a_2
& a_3
& a_4
& b_1
& b_2
& b_3
& b_4
& \kappa_1
& \kappa_2
& \kappa_3
& \kappa_4
& \kappa_5
\cr
(\emptyset,x)
& -x & 0 & -1 & 1 & 1 & -1
& 0 & 0 & 0 & 0
& 0 & 0 & 0 & 0
& 0 & 0 & 0 & 0 & 0
\cr
(\emptyset,y)
& -y & 0 & -1 & -1 & 1 & 1
& 0 & 0 & 0 & 0
& 0 & 0 & 0 & 0
& 0 & 0 & 0 & 0 & 0
\cr
(\emptyset,z)
& -z & -1 & 1 & 1 & 1 & 1
& 0 & 0 & 0 & 0
& 0 & 0 & 0 & 0
& 0 & 0 & 0 & 0 & 0
\cr
(\rho_0,x)
& 0 & -x & 0 & 0 & 0 & 0
& -1 & 1 & 1 & -1
& 0 & 0 & 0 & 0
& 0 & 0 & 0 & 0 & 0
\cr
(\rho_0,y)
& 0 & -y & 0 & 0 & 0 & 0
& -1 & -1 & 1 & 1
& 0 & 0 & 0 & 0
& 0 & 0 & 0 & 0 & 0
\cr
(\rho_1,x+z)
& 0 & 0 & -(x+z) & 0 & 0 & 0
& -1 & 0 & 0 & 0
& 1 & 0 & 0 & 0
& 0 & 0 & 0 & 0 & 0
\cr
(\rho_1,y+z)
& 0 & 0 & -(y+z) & 0 & 0 & 0
& -1 & 0 & 0 & 0
& 0 & 0 & 0 & 1
& 0 & 0 & 0 & 0 & 0
\cr
(\rho_2,x-z)
& 0 & 0 & 0 & -(x-z) & 0 & 0
& 0 & 1 & 0 & 0
& -1 & 0 & 0 & 0
& 0 & 0 & 0 & 0 & 0
\cr
(\rho_2,y+z)
& 0 & 0 & 0 & -(y+z) & 0 & 0
& 0 & -1 & 0 & 0
& 0 & 1 & 0 & 0
& 0 & 0 & 0 & 0 & 0
\cr
(\rho_3,x-z)
& 0 & 0 & 0 & 0 & -(x-z) & 0
& 0 & 0 & 1 & 0
& 0 & 0 & -1 & 0
& 0 & 0 & 0 & 0 & 0
\cr
(\rho_3,y-z)
& 0 & 0 & 0 & 0 & -(y-z) & 0
& 0 & 0 & 1 & 0
& 0 & -1 & 0 & 0
& 0 & 0 & 0 & 0 & 0
\cr
(\rho_4,x+z)
& 0 & 0 & 0 & 0 & 0 & -(x+z)
& 0 & 0 & 0 & -1
& 0 & 0 & 1 & 0
& 0 & 0 & 0 & 0 & 0
\cr
(\rho_4,y-z)
& 0 & 0 & 0 & 0 & 0 & -(y-z)
& 0 & 0 & 0 & 1
& 0 & 0 & 0 & -1
& 0 & 0 & 0 & 0 & 0
\cr
(a_1,x-y)
& 0 & 0 & 0 & 0 & 0 & 0
& -(x-y) & 0 & 0 & 0
& 0 & 0 & 0 & 0
& 1 & 0 & 0 & -1 & 0
\cr
(a_2,x+y)
& 0 & 0 & 0 & 0 & 0 & 0
& 0 & -(x+y) & 0 & 0
& 0 & 0 & 0 & 0
& -1 & 1 & 0 & 0 & 0
\cr
(a_3,x-y)
& 0 & 0 & 0 & 0 & 0 & 0
& 0 & 0 & -(x-y) & 0
& 0 & 0 & 0 & 0
& 0 & 1 & -1 & 0 & 0
\cr
(a_4,x+y)
& 0 & 0 & 0 & 0 & 0 & 0
& 0 & 0 & 0 & -(x+y)
& 0 & 0 & 0 & 0
& 0 & 0 & 1 & -1 & 0
\cr
(b_1,y+z)
& 0 & 0 & 0 & 0 & 0 & 0
& 0 & 0 & 0 & 0
& -(y+z) & 0 & 0 & 0
& -1 & 0 & 0 & 0 & 1
\cr
(b_2,x-z)
& 0 & 0 & 0 & 0 & 0 & 0
& 0 & 0 & 0 & 0
& 0 & -(x-z) & 0 & 0
& 0 & 1 & 0 & 0 & -1
\cr
(b_3,y-z)
& 0 & 0 & 0 & 0 & 0 & 0
& 0 & 0 & 0 & 0
& 0 & 0 & -(y-z) & 0
& 0 & 0 & 1 & 0 & -1
\cr
(b_4,x+z)
& 0 & 0 & 0 & 0 & 0 & 0
& 0 & 0 & 0 & 0
& 0 & 0 & 0 & -(x+z)
& 0 & 0 & 0 & -1 & 1
\cr
}.
$%
}
\endgroup
\end{center}
   Computing the cokernel gives
    \begin{equation*}
        (\mc D_\Delta)_\Q \cong S_\Q^4 \oplus S_\Q(-1)^3.
    \end{equation*}
    Since $(\mc D_\Delta)_\Q$ is free, we have that $\Tor_i^{S_\Q}(\Q,(\mc D_\Delta)_\Q)=0$ for every $i>0$ and $\overline \kp_\Q$ is an isomorphism in every degree. Taking Hilbert series in the presentation gives
    \begin{equation*}
        \operatorname{Hilb}_{\PP^*(\Delta)_\Q}(t) = \frac{1+t+2t^2+t^3}{(1-t)^3}.
    \end{equation*}
    In particular, $\dim_\Q \Pic(X_\Delta)_\Q = 1$ and $\dim_\Q \PP^2(\Delta)_\Q=11$. Since $|\Delta_1| = 5$, the threefold formulas recover
    \begin{equation*}
        \dim_\Q \ker(\kp^2_\Q) = 9, \qquad 
        \dim_\Q \im(\kp^2_\Q) = 2, \qquad 
        \dim_\Q \coker(\kp^2_\Q) = 0. \qedhere
    \end{equation*}
\end{example}

\begin{example}[Triangular prism]\label{TriPrism}
    Let $P\subseteq N_\R$ be the triangular prism with vertices
    \begin{align*}
        &v_1=(1,0,1),& &v_2=(0,1,1),& &v_3 = (-1,-1,1),\\
        &v_4= (1,0,-1),& &v_5=(0,1,-1),& &v_6=(-1,-1,-1).
    \end{align*}
    Let $\Delta$ be the fan over the faces of $P$. Its maximal cones are
    \begin{align*}
        \sigma_1&=\cone(v_1,v_2,v_3),&
        \sigma_2&=\cone(v_4,v_5,v_6),\\
        \sigma_3&=\cone(v_1,v_2,v_4,v_5),&
        \sigma_4&=\cone(v_2,v_3,v_5,v_6),\\
        \sigma_5&=\cone(v_1,v_3,v_4,v_6).
    \end{align*}
    Let $x,y,z$ be the basis of $M_\Q$ dual to the standard basis of $N_\Q$, so that $S_\Q \cong \Q[x,y,z]$. 
    The fan has one zero cone, six rays, nine two-dimensional cones, and five maximal cones. Hence
    \begin{align*}
        P_0(\Delta)_\Q &= S_\Q(-3) \oplus S_\Q(-2)^6 \oplus S_\Q(-1)^9 \oplus S_\Q^5,\\
        P_1(\Delta)_\Q &= S_\Q(-2)^3 \oplus S_\Q(-1)^{12} \oplus S_\Q^9.
    \end{align*}
    A computation of $\delta_\Delta$ gives
    \begin{equation*}
        (\mc D_\Delta)_\Q \cong S_\Q^5 \oplus S_\Q(-1)^3 \oplus (S_\Q/(x,y))(-1).
    \end{equation*}
    The nonfree summand has the Koszul resolution
    \begin{equation*}
        0 \longrightarrow  S_\Q(-3) \stackrel{{ \footnotesize \begin{pmatrix}-y \\ x \end{pmatrix}}}{\longrightarrow} S_\Q(-2)^2  \stackrel{{ \footnotesize \begin{pmatrix} x & y \end{pmatrix}}}{\longrightarrow} S_\Q(-1) \longrightarrow
            (S_\Q/(x,y))(-1) \longrightarrow 0.
    \end{equation*}
    Consequently,
    \begin{equation*}
        \Tor_1^{S_\Q}(\Q,(\mc D_\Delta)_\Q) = \Q(-2)^2, \qquad \Tor_2^{S_\Q}(\Q,(\mc D_\Delta)_\Q) \cong \Q(-3).
    \end{equation*}
    Theorem \ref{thm: intro-defect sequence} therefore gives
    \begin{equation*}
        \coker(\overline \kp^2_\Q) = \Q^2, \qquad \ker(\overline \kp_\Q^3) \cong \Q.
    \end{equation*}
    The same presentation gives 
    \begin{equation*}
        \operatorname{Hilb}_{\PP^*(\Delta)_\Q}(t) = \frac{1+t+t^2+2t^3}{(1-t)^3}.
    \end{equation*}
    so $\dim_\Q \Pic(X_\Delta)_\Q = 1$ and $\dim_\Q \PP^2(\Delta)_\Q=10$. Since $|\Delta_1| = 6$, the threefold formulas give
    \begin{equation*}
        \dim_\Q \ker(\kp^2_\Q) = 9, \qquad
        \dim_\Q \im(\kp^2_\Q) = 1, \qquad
        \dim_\Q \coker(\kp^2_\Q) = 2.
    \end{equation*}
    The nonfree summand $(S_\Q/(x,y))(-1)$ is supported on the $z$-axis, which is fixed by the order-three lattice symmetry that cyclically permutes the top and bottom triples of rays.
\end{example}

We now revisit the examples used by Katz--Payne to exhibit failures of surjectivity and injectivity for nonsimplicial fans \cite[Section 4]{katz2008piecewise}.

\begin{example}[The fan over a cube]\label{ex: cube}
Let $\Delta$ be the fan over the faces of the cube with vertices at $(\pm 1, \pm 1, \pm 1)$. Fulton--Sturmfels and Katz--Payne study this fan in \cite{fulton1997intersection}*{Example 2.3} and \cite{katz2008piecewise}*{Example 4.2}, respectively. They compute:
\vskip .2in
\begin{center}
\begin{tabular}{cccc}
\hline
 & $\rank \A_T^i(X_\Delta)$ & $\rank M \cdot \A_T^{i-1}(X_\Delta)$ & $\rank \A^i(X_\Delta)$ \\
\hline
$i=0$ & $1$ & $0$ & $1$  \\
$i=1$ & $4$ & $3$ & $1$  \\
$i=2$ & $11$ & $9$ & $5$  \\
$i=3$ & $23$ & $22$ & $1$  \\
\hline
\end{tabular}
\end{center}
\vskip .2in

Here, $\dim_\Q \Pic(X_\Delta)_\Q = 1$ and $\dim_\Q \PP^2(\Delta)_\Q = 11$, so the threefold formulas give

\begin{equation*}
        \dim_\Q \ker(\kp^2_\Q) = 9, \qquad
        \dim_\Q \im(\kp^2_\Q) = 2, \qquad
        \dim_\Q \coker(\kp^2_\Q) = 3.
    \end{equation*}
   
\end{example}

\begin{example}[Fulton's threefold]
Let $\Delta'$ be obtained from the fan in Example \ref{ex: cube} by replacing the ray through $(1,1,1)$ with the ray through $(1,2,3)$. Fulton shows that the group $\A^1(X_{\Delta'})$ vanishes \cite{fultonToric}, and Katz--Payne compute \cite[Example 4.3]{katz2008piecewise}
\vskip .2in
\begin{center}
\begin{tabular}{cccc}
\hline
 & $\rank \A_T^i(X_{\Delta'})$ & $\rank M \cdot \A_T^{i-1}(X_{\Delta'})$ & $\rank \A^i(X_{\Delta'})$ \\
\hline
$i=0$ & $1$ & $0$ & $1$  \\
$i=1$ & $3$ & $3$ & $0$  \\
$i=2$ & $8$ & $6$ & $5$  \\
$i=3$ & $20$ & $16$ & $1$  \\
\hline
\end{tabular}
\end{center}
\vskip .2in
$\Pic(X_{\Delta'})_\Q =0$ and $\dim_\Q \PP^2(\Delta')_\Q = 8$, so the threefold formulas give

\begin{equation*}
        \dim_\Q \ker(\kp^2_\Q) = 6, \qquad
        \dim_\Q \im(\kp^2_\Q) = 2, \qquad
        \dim_\Q \coker(\kp^2_\Q) = 3.
    \end{equation*}
\end{example}

\begin{example}[Perturbed cube]
Let $\Delta''$ be obtained from the fan in Example \ref{ex: cube} by replacing the rays through $(1,1,1)$ and $(1,-1,1)$ with the rays through $(1,1,2)$ and $(1,-1,2)$, respectively. The resulting toric threefold $X_{\Delta''}$ is projective and $\Q$-Fano. Katz--Payne compute \cite[Example 4.4]{katz2008piecewise}
\vskip .2in
\begin{center}
\begin{tabular}{cccc}
\hline
 & $\rank \A_T^i(X_{\Delta''})$ & $\rank M \cdot \A_T^{i-1}(X_{\Delta''})$ & $\rank \A^i(X_{\Delta''})$ \\
\hline
$i=0$ & $1$ & $0$ & $1$  \\
$i=1$ & $4$ & $3$ & $1$  \\
$i=2$ & $10$ & $9$ & $5$  \\
$i=3$ & $22$ & $19$ & $1$  \\
\hline
\end{tabular}
\end{center}
\vskip .2in
Here $\dim_\Q \Pic(X_{\Delta''})_\Q = 1$ and $\dim_\Q \PP^2(\Delta'')_\Q = 10$, and hence the threefold formulas give
\begin{equation*}
        \dim_\Q \ker(\kp^2_\Q) = 9, \qquad
        \dim_\Q \im(\kp^2_\Q) = 1, \qquad
        \dim_\Q \coker(\kp^2_\Q) = 4.
    \end{equation*}
Projectivity makes $\kp^3_\Q$ surjective. Since the degree-three source of the normalized map has dimension $22-19 = 3$, the table also gives
\begin{equation*}
    \dim_\Q \ker(\overline \kp^3_\Q) = (22- 19) - 1 =2.
\end{equation*}
Thus $\overline \kp_\Q$ has nonzero defects in both degrees two and three.
\end{example}

\bibliography{bib}{}

\end{document}